\documentclass[11pt]{article}
\usepackage{geometry}
\usepackage{graphicx} % Required for inserting images
\usepackage{amssymb, amsmath, color, amsfonts, amsthm,verbatim,enumerate,authblk,url}
\usepackage{graphicx, graphics, epsf, epsfig}
\usepackage{longtable,supertabular,multicol}
\usepackage{catchfile}
\usepackage{cite}
\usepackage{tikz}
\usepackage{xurl}

\newcommand{\N}{\mathbb N}

\allowdisplaybreaks

\newtheorem{theorem}{Theorem}

\newtheorem{corollary}[theorem]{Corollary}

\theoremstyle{definition}
\newtheorem{definition}[theorem]{Definition}

\newcommand{\Pgraph}{\overline{P_2 \cup P_3}}
\newcommand{\tw}{\operatorname{tw}}

\title{Existence of Folkman graphs arrowing triangles}
\author{Richard M. Low\thanks{Department of Mathematics, San Jose State University, San Jose, USA} , Stanis{\l}aw Radziszowski\thanks{Department of Computer Science, Rochester Institute of Technology, Rochester, USA} , William J. Wesley\thanks{Discrete Mathematics Group, Institute for Basic Science (IBS), Daejeon, South Korea}}
\date{\today}

\begin{document}

\maketitle
\vspace{-2em}
\begin{abstract}
    Using the girth Ramsey theorem of Reiher and Rödl, we show that for every graph $H$ of treewidth at least three and every positive integer $k$, there exists an $H$-free graph such that every $k$-coloring of its edges contains a monochromatic triangle. In particular, this resolves the existence question for the edge Folkman number $F_e(K_3,K_3;\overline{P_2\cup P_3})$, completing the classification of the existence of $F_e(K_3,K_3;H)$ for graphs $H$ on at most five vertices. We also announce a complete classification for arbitrary forbidden graphs.
\end{abstract}

\section{Introduction and main result}
Given a graph $G$ and graphs $H_1, \dots, H_k$, we say that $G \to (H_1,\dots,H_k)^e$ if every $k$-edge coloring of $G$ contains a monochromatic copy of $H_i$ in color $i$ for some $i$. The (edge) Folkman number $F_e(H_1,\dots, H_k; H)$ is the smallest number of vertices in an $H$-free graph $G$ with $G \to (H_1,\dots, H_k)^e$. Such a graph $G$ is called a \emph{Folkman $(H_1,\dots, H_k;H)$ graph}, or simply a \emph{Folkman graph} when the parameters are clear. These numbers do not necessarily exist for given choices of $H_i$ and $H$. The two-color case with $H_1 = H_2 = K_3$ has been studied extensively. The classical Ramsey theoretic result, the ``theorem on friends and strangers," states $K_6 \to (K_3,K_3)^e$, so $F_e(K_3,K_3;H)$ exists for all graphs $H$ with at least 7 vertices. But for smaller $H$, determining the existence and exact value of $F_e(K_3,K_3;H)$ is an intriguing problem. Notably, $F_e(K_3,K_3;K_4)$ is still unknown, and improving the bounds remains a significant research area in computational Ramsey theory \cite{DudekRodlFolkman,LangeRadzXuFolkman}.  

For graphs $H$ with 5 or fewer vertices, as of earlier this year, the only graphs for which the existence of $F_e(K_3,K_3;H)$ was unknown were $H = W_5 = K_1 + C_4$, the wheel graph on 5 vertices, and $H = \overline{P_2 \cup P_3}$ \cite{XuLiangRadz,HassanJiangNarvaezRadzXuVertexFolkman}. In May 2026, Hassan, Radziszowski, and Van Overberghe \cite{hassan2026smallfolkmangraphsarrowing} resolved the former case by finding an explicit graph that gives $F_e(K_3,K_3;W_5) \le 64$ and proved some structural conditions on a hypothetical witness Folkman graph for the latter case. 

In this note we prove the existence of a Folkman $(K_3,K_3;\overline{P_2 \cup P_3})$ graph. The key ingredient is a deep result of Reiher and R\"odl \cite{reiher2023girthramseytheorem}. For simplicity, we will state it only for graphs, but a stronger version that extends to hypergraphs holds. We will also need the following definition: 

\begin{definition}
    Let $H$ be a graph. A collection $\mathcal C$ of graphs isomorphic to $H$ is a \emph{forest of copies of $H$} if there exists an enumeration $H_1,\dots, H_{|\mathcal C|}$ of $\mathcal C$ such that for $2 \le j \le |\mathcal C|$, the set $Z_j = \big( \bigcup_{i < j} V(H_i) \big) \cap V(H_j)$ satisfies either of the following two conditions:
    \begin{enumerate}[(i)]
        \item $|Z_j| \le 1$,
        \item $Z_j \in \big( \bigcup_{i < j} E(H_i) \big) \cap E(H_j)$.
    \end{enumerate}

    An \emph{$H$-forest} is a graph with  vertex set $\bigcup_{H_i \in \mathcal C} V(H_i)$ and edge set $\bigcup_{H_i \in \mathcal C} E(H_i)$, where $\mathcal C$ is a forest of copies of $H$. A graph $G$ is a \emph{partial $H$-forest} if it is an induced subgraph of an $H$-forest. 

\end{definition}
In simpler terms, an $H$-forest is formed by successively taking copies of $H$ and either gluing them together at \emph{single} vertices or edges, or inserting a new disjoint copy. An example of a $K_3$-forest is given in Figure \ref{FigK3forest}. The main result we need states that for a graph $H$, there exist graphs $G$ with  $G \to(H,\dots, H)$ that locally look like $H$-forests.

% A forest of triangles (K_3-forest), as in Definition 1.
% Triangles are numbered in an enumeration H_1, ..., H_10 that witnesses the
% forest condition: each new triangle meets the union of the earlier ones in
% at most one vertex, or in exactly one edge that is already present.
%   - thick accent edges: edges along which two triangles are glued
%   - large accent dots:  single vertices at which a triangle is glued

\usetikzlibrary{calc}

\definecolor{trifill}{RGB}{214,228,245}
\definecolor{triedge}{RGB}{40,60,95}
\definecolor{accent}{RGB}{200,70,50}

\tikzset{
  vtx/.style    = {circle, fill=triedge, inner sep=0pt, minimum size=4pt},
  cutvtx/.style = {circle, fill=accent,  inner sep=0pt, minimum size=7pt},
  gluedge/.style= {accent, line width=1.8pt},
  lbl/.style    = {font=\small, text=triedge},
}

% \tri{A}{B}{C}{index}: filled triangle with its enumeration index at the centroid
\newcommand{\tri}[4]{%
  \filldraw[fill=trifill, draw=triedge, line width=0.7pt, line join=round]
    (#1) -- (#2) -- (#3) -- cycle;
  \node[lbl] at (barycentric cs:#1=1,#2=1,#3=1) {$#4$};
}

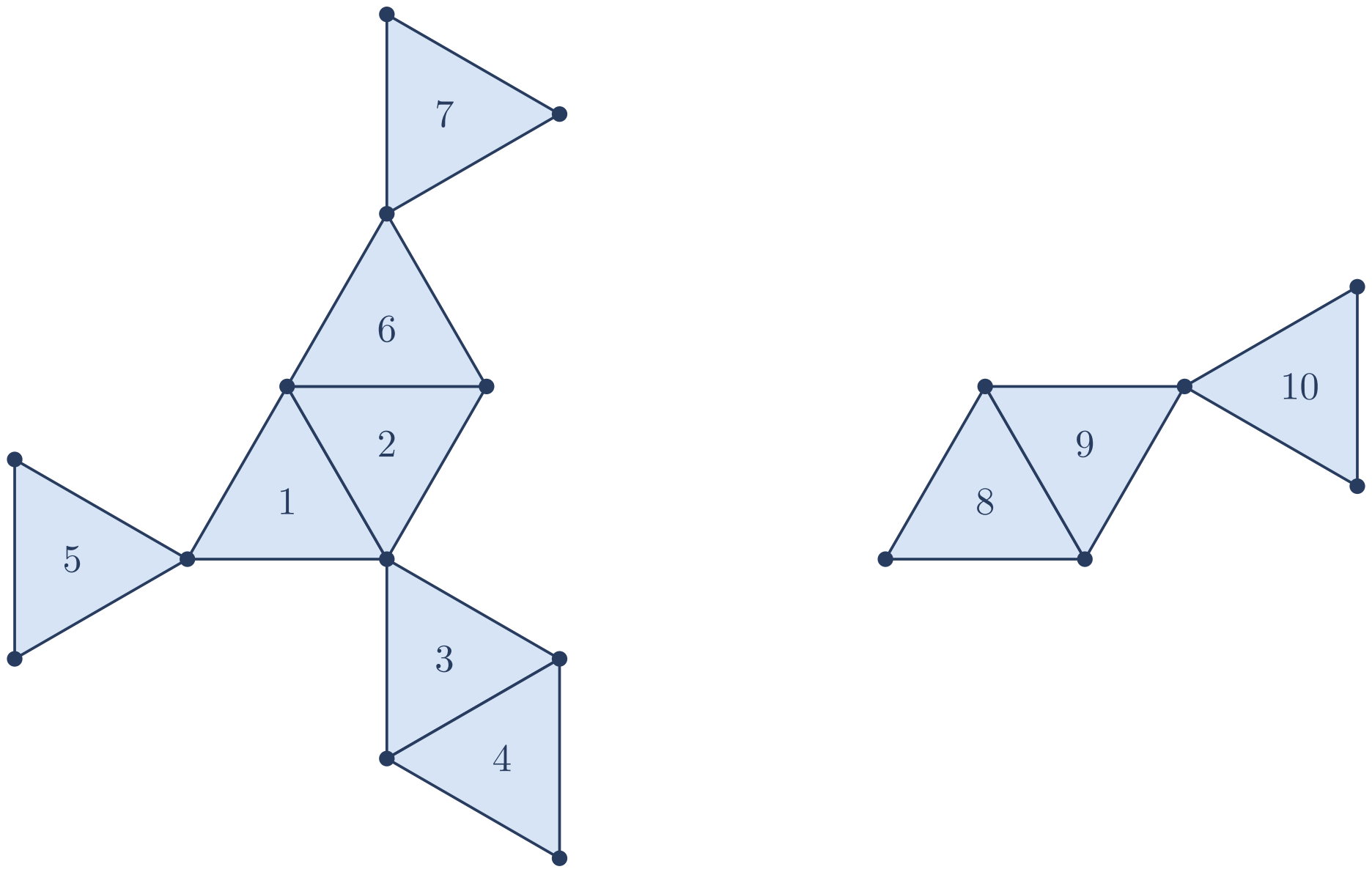
\begin{figure}
\begin{center}
\begin{tikzpicture}[scale=0.9]
  % ---------- Component 1 ----------
  \coordinate (a) at (0,0);
  \coordinate (b) at (2,0);
  \coordinate (c) at (1,1.732);
  \coordinate (d) at (3,1.732);       % glued to H_1 along bc
  \coordinate (e) at (3.732,-1);      % H_3 glued at b
  \coordinate (f) at (2,-2);
  \coordinate (g) at (3.732,-3);      % glued to H_3 along ef
  \coordinate (k) at (-1.732,1);      % H_5 glued at a
  \coordinate (l) at (-1.732,-1);
  \coordinate (j) at (2,3.464);       % glued to H_2 along cd
  \coordinate (m) at (3.732,4.464);   % H_7 glued at j
  \coordinate (n) at (2,5.464);

  \tri{a}{b}{c}{1}
  \tri{b}{d}{c}{2}
  \tri{b}{e}{f}{3}
  \tri{e}{g}{f}{4}
  \tri{a}{l}{k}{5}
  \tri{c}{d}{j}{6}
  \tri{j}{m}{n}{7}

  % ---------- Component 2 (H_8 meets nothing earlier) ----------
  \coordinate (p) at (7,0);
  \coordinate (q) at (9,0);
  \coordinate (r) at (8,1.732);
  \coordinate (s) at (10,1.732);      % glued to H_8 along qr
  \coordinate (t) at (11.732,2.732);  % H_10 glued at s
  \coordinate (u) at (11.732,0.732);

  \tri{p}{q}{r}{8}
  \tri{q}{s}{r}{9}
  \tri{s}{u}{t}{10}

  % ---------- Highlight the gluings ----------
  % % \draw[gluedge] (b) -- (c);
  % \draw[gluedge] (c) -- (d);
  % \draw[gluedge] (e) -- (f);
  % \draw[gluedge] (q) -- (r);

  \foreach \v in {a,b,c,d,e,f,g,k,l,j,m,n,p,q,r,s,t,u}
    \node[vtx] at (\v) {};
  % \foreach \v in {a,b,j,s}
  %   \node[cutvtx] at (\v) {};
\end{tikzpicture}
\end{center}
\label{FigK3forest}
\caption{Example of a $K_3$-forest with copies labeled in the order in which they are added to the forest.}
\end{figure}

\begin{theorem}[Reiher--R\"odl \cite{reiher2023girthramseytheorem}, Theorem 1.6] \label{ThmReiherRodl}
    For every graph $H$ and all $k,n \in \N$ there exists a graph $G$ with $G \to (\underbrace{H,\dots, H}_k)^e$ such that every set $X \subseteq V(G)$ whose size is at most $n$ induces a partial $H$-forest in $G$. 
\end{theorem}

The graph $G$ produced by Theorem \ref{ThmReiherRodl} has strong structural constraints which effectively forbid certain subgraphs. We can exploit this to find Folkman graphs. First, we recall a few definitions pertaining to treewidth. 

A \emph{tree decomposition} of a graph $G $ is a tree $T$ whose nodes $X_1,\dots, X_t$ are subsets of $V(G)$ called \emph{bags} such that 

\begin{enumerate}[(i)]
    \item For each vertex $v \in V(G)$, there is some bag that contains $v$ and the bags containing $v$ induce a connected subtree of $T$.
    \item For each edge $\{u,v\} \in E(G)$, there is some bag that contains both $u$ and $v$. 
\end{enumerate}

The \emph{width} of a tree decomposition is defined to be the maximum size of a bag, minus one. The \emph{treewidth} of $G$, denoted $\tw(G)$, is the minimum width among all tree decompositions of $G$. As the name suggests, treewidth roughly measures how close a graph is to a tree, and indeed, graphs of treewidth at most 1 are exactly forests. Graphs of bounded treewidth play an important role in algorithmic graph theory, and it is possible to solve some NP-hard problems efficiently on classes of graphs with bounded treewidth. We refer the reader to \cite{BodlaenderTreewidthGuide} for a more detailed survey on the applications of treewidth. 

It follows quickly from the definition that if $H$ is a minor of $G$, then $\tw(H) \le \tw(G)$. Then the Graph Minor Theorem \cite{RS-GM20} implies that for all $k$, the graphs of treewidth at most $k$ are characterized by a finite list of forbidden minors. Graphs of treewidth at most 1 are those that do not have a $K_3$ minor, and it was shown in \cite{WaldColbournPartial2Trees} that the graphs of treewidth at most 2 are those that do not have a $K_4$ minor. 

% A graph is \emph{chordal} if every induced cycle has length 3. The \emph{treewidth} of a graph $G$, denoted $\tw(G)$, can be defined as 
% $$\tw(G) := \min \{ \omega(H) - 1 : H \text{ is a chordal graph containing $G$}\},$$ though we remark that there are several other equivalent definitions.

\begin{theorem}\label{ThmTreewidthAndK3Arrowing}
    If $H$ has treewidth at least $3$, then for all $k \in \N$ there exists a Folkman $(\underbrace{K_3,\dots, K_3}_k;H)$ graph. 
\end{theorem}

\begin{proof}
     Theorem \ref{ThmReiherRodl} states that there is some graph $G$ with $G \to (\underbrace{K_3,\dots,K_3}_k)^e$ such that for every subset $X \subseteq V(G)$ of size $|V(H)|$, the induced subgraph $G[X]$ is a partial $K_3$-forest. It is straightforward to see (via induction, say) that $K_3$-forests have treewidth at most 2. Suppose $G$ contains a subgraph $H'$ isomorphic to $H$. Then we have $$\tw(H)=\tw(H') \le \tw(G[V(H')]) \le 2 ,$$
    
    which contradicts $\tw(H) \ge 3$. Therefore $G$ does not contain $H$ and is the desired Folkman graph.  
\end{proof}

The graph $\Pgraph$ is $K_4$ with one subdivided edge and thus has treewidth at least 3 by the preceding discussion (in fact, it is exactly 3). We obtain the following result immediately.  
\begin{corollary}\label{P2P3Existence}
    There exists a Folkman $(K_3,K_3;\Pgraph)$ graph. 
\end{corollary}

\section{Further results and future directions}

The argument presented in this note completes the classification of the existence of $F_e(K_3,K_3;H)$ for $H$ on at most 5 vertices, and recall that for $H$ on at least 7 vertices, $F_e(K_3,K_3;H)$ is known to exist. Thus the existence question remains only for $H$ on 6 vertices. We have resolved this case as well, and we announce the following result, whose proof will be presented in a future version of this manuscript. An unpolished version of this proof and a Lean certificate for Corollary \ref{P2P3Existence} can be found at \url{https://github.com/wjwesley/Lean-Proofs/tree/main/FolkmanExistence}.

\begin{theorem}\label{Thm6vertex}
    For all graphs $H$, the number $F_e(K_3,K_3;H)$ exists if and only if $|V(H)| \ge 7$ or $\tw(H) \ge 3$. 
\end{theorem}

Corollary \ref{P2P3Existence} guarantees the existence of $F_e(K_3,K_3;\Pgraph)$, but does not extract an explicit construction to give a bound. In \cite{hassan2026smallfolkmangraphsarrowing} it is shown that $F_e(K_3,K_3;\Pgraph) \ge F_e(K_3,K_3;K_4)$. But finding small Folkman $(K_3,K_3;K_4)$ graphs is already quite hard, so we expect that computing $F_e(K_3,K_3;\Pgraph)$ will be even more difficult. We remark that Hassan has reported an explicit Folkman $(K_3,K_3;\Pgraph)$ graph constructed via different methods \cite{HassanPersonalComm}. 

\section*{Acknowledgments}
We acknowledge that the main proofs were found while chatting with an LLM and recognize that Boucic and Jain also recently found similar proofs with LLMs \cite{JainGithub,BoucicGithub}. This manuscript was human-written except for LLM proofreading.     

The third author was supported by the Institute for Basic Science (IBS-R029-C1).

\bibliographystyle{plain}
\bibliography{references}
\end{document}